\documentclass[11pt]{amsart}

\usepackage{amscd, amsfonts, amsmath, amssymb, amsthm, mathrsfs, appendix, enumerate, graphicx, epsfig, float, graphicx, hyperref, pdfpages, tikz, mathtools, comment, tikz-cd, multicol, graphicx, xcolor, epstopdf}
\usepackage[all,cmtip]{xy}

\usetikzlibrary{shapes,shadows,arrows,trees}

\makeatletter
\@namedef{subjclassname@2020}{Mathematics Subject Classification \textup{2020}}

\newtheorem{theorem}[equation]{Theorem}
\newtheorem{corollary}[equation]{Corollary}
\newtheorem{lemma}[equation]{Lemma}
\newtheorem{proposition}[equation]{Proposition}
\newtheorem{definition}[equation]{Definition}
\newtheorem{example}[equation]{Example}

\numberwithin{equation}{section}
\newtheorem*{theoremintro}{Theorem}
\newtheorem*{corollaryintro}{Corollary}

\newcommand{\Aut}{\operatorname{Aut}}

\newcommand{\Out}{\operatorname{Out}}

\DeclareRobustCommand{\A}{\mathcal{A}}
\DeclareRobustCommand{\B}{\mathcal{B}}
\DeclareRobustCommand{\D}{\mathcal{D}}
\DeclareRobustCommand{\E}{\mathcal{E}}

\newcommand{\GL}{\operatorname{GL}}

\newcommand{\Prod}{\operatorname{Prod}}
\newcommand{\SK}{\mathcal{S}_K}
\newcommand{\id}{\mathrm{id}}
\newcommand{\odd}{\mathrm{odd}}

\begin{document}
\title[Twisted conjugacy in virtual Artin groups]{Twisted conjugacy in virtual Artin groups and twisted virtual braid groups}

\author{Pravin Kumar}
\email{pravin444enaj@gmail.com}
\address{Beijing Institute of Mathematical Sciences and Applications, Beijing 101408, China.}

\author{Mahender Singh}
\email{mahender@iisermohali.ac.in}
\address{Department of Mathematical Sciences, Indian Institute of Science Education and Research (IISER) Mohali, Sector 81,  S. A. S. Nagar, P. O. Manauli, Punjab 140306, India.}


\begin{abstract}
A group is said to have the $R_\infty$-property if each of its automorphisms has infinitely many twisted conjugacy classes. We investigate this property for the virtual Artin groups $VA[\Gamma]$, and for the twisted virtual braid groups $TVB_n$.  We construct two characteristic quotients of $VA[\Gamma]$ that can be defined without any knowledge of its automorphism group. The first is the Artin group of the even Coxeter graph $\bar\Gamma$ obtained from $\Gamma$ by contracting its odd components. The second is the lamplighter group $\mathbb{Z}_2\wr\mathbb{Z}$, which arises when every label of $\Gamma$ is odd or $\infty$ and the odd-labelled edges connect all the vertices. Combining these quotients with a reduction to connected graphs, we prove that $VA[\Gamma]$ has the $R_\infty$-property for each spherical Coxeter graph $\Gamma$ having a connected component other than $\B_3$, $\B_4$, $\D_4$, $\mathcal{F}_4$, $\mathcal{H}_3$, $\mathcal{H}_4$, for each right-angled graph, and for the affine graphs $\tilde\A_1$, $\tilde\A_2$ and $\tilde{\mathcal C}_2$. For the remaining Coxeter graphs, we reduce the problem to the determination of the outer automorphism group of $VA[\Gamma]$. We also prove that $TVB_n$ has the $R_\infty$-property for $n\geq5$, and that $TVB_2$ has it as well. 
\end{abstract}

\maketitle

\section{Introduction}\label{sec:intro}
Let $G$ be a group and $\phi\in\Aut(G)$. Two elements $x,y\in G$ are said to be \emph{$\phi$-twisted conjugate} if $y=gx\phi(g)^{-1}$ for some $g\in G$. The number $R(\phi)$ of $\phi$-twisted conjugacy classes is called the \emph{Reidemeister number} of $\phi$, and $G$ is said to have the \emph{$R_\infty$-property} if $R(\phi)=\infty$ for each $\phi\in\Aut(G)$. The notion of twisted conjugacy originates in Nielsen--Reidemeister fixed point theory, where the Reidemeister number of a self-map of a space is an upper bound for its Nielsen number and coincides with the Reidemeister number of the induced endomorphism of the fundamental group of the space. Determining which groups have the $R_\infty$-property has become an active area of research, and the property is now known for many families of groups arising in geometry and topology. Among these are several families related to braids and Artin groups, namely, braid groups and mapping class groups of finite type surfaces \cite{MR2644279}, mapping class groups of infinite type surfaces \cite{MR5022858}, virtual braid groups \cite{MR4797462}, non-abelian right-angled Artin groups \cite{MR4229464, Witdouck}, several classes of spherical, affine and large-type Artin groups \cite{MR4504121, Soroko-LP, SV24}, as well as groups with infinitely many ends \cite{MR5047846}. On the other hand, the property is quite sensitive to the group; for instance, the lamplighter group $\mathbb{Z}_n\wr\mathbb{Z}$ has the $R_\infty$-property if and only if $2$ or $3$ divides $n$ \cite{MR2274719}.
\par

Virtual Artin groups were introduced by Bellingeri, Paris, and Thiel \cite{MR4753773} as a common generalisation of Artin groups and of the virtual braid groups $VB_n$ of Kauffman and Kamada \cite{MR2351010, MR1721925}. For each Coxeter graph $\Gamma$, the virtual Artin group $VA[\Gamma]$ is generated by a copy $\{\sigma_s\}$ of the standard generators of the Artin group $A[\Gamma]$ and a copy $\{\tau_s\}$ of the standard generators of the Coxeter group $W[\Gamma]$, subject to mixed relations that imitate the action of $W[\Gamma]$ on its root system. For $\Gamma=\A_{n-1}$, one recovers $VB_n$. It is known that $VA[\Gamma]$ is a semidirect product $KVA[\Gamma]\rtimes W[\Gamma]$, where $KVA[\Gamma]$ is an Artin group whose standard generators are indexed by the root system of $\Gamma$. Linear representations, crystallographic quotients and twisted conjugacy of virtual Artin groups were investigated in \cite{DKNS}, where it is proved that right-angled virtual Artin groups have the $R_\infty$-property, and the following question is raised \cite[Question 4.3]{DKNS}.
\begin{quote}
\emph{Which virtual Artin groups have the $R_\infty$-property?}
\end{quote}
Closely related to virtual Artin groups are the twisted virtual braid groups $TVB_n$ introduced in \cite{MR4812005}, which are the braid groups of Bourgoin's twisted links \cite{MR2443243}. In fact, $TVB_n$ is a retract of $VA[\B_n]$ \cite{KS-Aut}.
\par

The aim of this paper is to answer the preceding question for a large class of Coxeter graphs, including all spherical graphs except six, all right-angled graphs and three affine graphs. A key feature of our approach is that most of our arguments do not require any knowledge of the automorphism group of $VA[\Gamma]$, which is known only in a few cases \cite{MR4117062, KS-Aut}. In \cite{KS-Aut}, the outer automorphism group $\Out(VA[\Gamma])$ is computed for $\Gamma$ of type $\B_n$ $(n\geq5)$, $\D_n$ $(n\geq5)$, $\E_6$, $\E_7$, $\E_8$, and so is $\Out(TVB_n)$ for $n\geq5$. Our first main result uses this computation for the type $\B_n$.

\begin{theoremintro}[Theorem~\ref{thm:Rinfty} and Proposition~\ref{prop:Rinf-TVB2}]\label{thmI:B}
The virtual Artin group $VA[\B_n]$ and the twisted virtual braid group $TVB_n$ have the $R_\infty$-property for $n\ge5$. Moreover, $TVB_2$ has the $R_\infty$-property.
\end{theoremintro}

The proof rests on a uniform argument showing that the identity automorphism and the mirror involution have infinite Reidemeister number on every semidirect product $K\rtimes W[\Gamma]$, where $K$ is a $W[\Gamma]$-invariant standard parabolic subgroup of $KVA[\Gamma]$ (Proposition~\ref{prop:Rinv}). For $TVB_2$, we use instead a characteristic lamplighter quotient.
\par

For general Coxeter graphs, we need the following notions. Let $\Gamma$ be a Coxeter graph with vertex set $S$ and Coxeter matrix $(m_{s,t})_{s,t\in S}$. Let $\Gamma_{\odd}$ be the graph with vertex set $S$ in which $s\neq t$ are joined by an edge if and only if $m_{s,t}$ is odd. The connected components of $\Gamma_{\odd}$ are called the \emph{odd components} of $\Gamma$. We say that $\Gamma$ is \emph{odd-complete} if $m_{s,t}$ is odd or $\infty$ for all $s\neq t$, and that $\Gamma$ \emph{splits along $\infty$} if $S=S_1\sqcup S_2$ with $S_1,S_2\neq\emptyset$ and $m_{s,t}=\infty$ for all $s\in S_1$ and $t\in S_2$. Further, the \emph{odd contraction} $\bar\Gamma$ of $\Gamma$ (Definition~\ref{def:oddcontraction}) is an even Coxeter graph whose vertices are the odd components of $\Gamma$. Our second main result is the following.

\begin{theoremintro}[Theorem~\ref{thm:Rinf-main}]\label{thmI:main}
Let $\Gamma$ be a finite Coxeter graph with at least one vertex. Then $VA[\Gamma]$ has the $R_\infty$-property if at least one connected component $\Gamma_0$ of $\Gamma$ satisfies one of the following conditions:
\begin{enumerate}
\item $\Gamma_0$ has exactly one vertex, or $\Gamma_0$ splits along $\infty$.
\item The Artin group $A[\bar\Gamma_0]$ is torsion-free and has the $R_\infty$-property; for instance, $A[\bar\Gamma_0]$ is a non-abelian right-angled Artin group, or $\bar\Gamma_0\in\{I_2(2k)\ (k\geq2),\ \tilde{\mathcal C}_2\}$, or $\bar\Gamma_0$ has at least two vertices and $\bar m_{s,t}$ is finite and at least $4$ for all distinct vertices $s,t$.
\item $\Gamma_0$ is odd-complete and $(\Gamma_0)_{\odd}$ is connected.
\item $\Gamma_0$ is one of $\A_n$ $(n\geq1)$, $\B_n$ $(n\geq5)$, $\D_n$ $(n\geq5)$, $\E_6$, $\E_7$, $\E_8$.
\end{enumerate}
\end{theoremintro}

The key new ingredients in the proof are the following. Firstly, the normal closure $T[\Gamma]$ of the torsion generators $\tau_s$ satisfies $VA[\Gamma]/T[\Gamma]\cong A[\bar\Gamma]$, and it is a characteristic subgroup whenever $A[\bar\Gamma]$ is torsion-free (Proposition~\ref{prop:Rinf-VAmodT}). This transfers the $R_\infty$-property from Artin groups to virtual Artin groups. Secondly, when $\Gamma$ is odd-complete and $\Gamma_{\odd}$ is connected, the quotient $VA[\Gamma]/[T[\Gamma],T[\Gamma]]$ is the lamplighter group $\mathbb{Z}_2\wr\mathbb{Z}$ (Theorem~\ref{thm:Rinf-lamplighter}). Thirdly, each automorphism of the form $c_g\circ\zeta_\Gamma^a\circ\tilde\kappa$, where $\zeta_\Gamma$ is the mirror involution and $\tilde\kappa$ is induced by a graph automorphism, has infinite Reidemeister number (Proposition~\ref{prop:Rinf-graphaut}). The last assertion is proved by passing to a characteristic quotient that contains a Coxeter group with finite index, and then applying Soroko's theorem on length-preserving automorphisms of Coxeter groups \cite{Soroko-LP}. Finally, a theorem of Gavazzi \cite{MR5059913} on direct product decompositions of virtual Artin groups reduces the problem to connected graphs (Proposition~\ref{prop:Rinf-products}). Combining the preceding theorem with the classification of spherical and affine Coxeter graphs, we deduce the following result.

\begin{corollaryintro}[Corollary~\ref{cor:Rinf-spherical}]\label{corI}
The following assertions hold:
\begin{enumerate}
\item Let $\Gamma$ be spherical. Then $VA[\Gamma]$ has the $R_\infty$-property, unless possibly each connected component of $\Gamma$ is one of $\B_3$, $\B_4$, $\D_4$, $\mathcal{F}_4$, $\mathcal{H}_3$, $\mathcal{H}_4$.
\item Every right-angled virtual Artin group has the $R_\infty$-property.
\item $VA[\tilde\A_1]$, $VA[\tilde\A_2]$ and $VA[\tilde{\mathcal C}_2]$ have the $R_\infty$-property.
\end{enumerate}
\end{corollaryintro}

Part (2) of the preceding result recovers \cite[Theorem 4.2]{DKNS}, and for $\Gamma=\A_n$ with $n\geq4$ our argument gives a new proof of a part of the theorem of Dekimpe, Gon\c{c}alves, and Ocampo \cite{MR4797462} that the virtual braid groups have the $R_\infty$-property. For each of the six exceptional spherical graphs $\B_3$, $\B_4$, $\D_4$, $\mathcal{F}_4$, $\mathcal{H}_3$, $\mathcal{H}_4$, the torsion quotient $A[\bar\Gamma]$ is free abelian and $\Gamma$ is not odd-complete, so that neither of our characteristic quotients suffices. However, Proposition~\ref{prop:Rinf-graphaut} shows that, for an arbitrary finite Coxeter graph $\Gamma$, the group $VA[\Gamma]$ has the $R_\infty$-property as soon as $\Out(VA[\Gamma])$ is generated by the classes of $\zeta_\Gamma$ and of the automorphisms $\tilde\kappa$ with $\kappa\in\Aut(\Gamma)$. Thus, the remaining cases reduce to the determination of $\Out(VA[\Gamma])$. The status of the irreducible spherical, affine and right-angled types is summarised in Table~\ref{tab:Rinf}.
\par

The layout of the paper is as follows. In Section~\ref{sec:prelim}, we recall the definitions of virtual Artin groups and twisted virtual braid groups, and the results on their automorphism groups that we need. In Section~\ref{sec:tools}, we collect some tools from twisted conjugacy. In Section~\ref{sec:Bn}, we consider $VA[\B_n]$ and $TVB_n$, and in Section~\ref{sec:Rinfty}, we consider general virtual Artin groups.
\medskip

\section{Preliminaries}\label{sec:prelim}
\subsection{Virtual Artin groups}\label{subsec:prelim-va}
A {\it Coxeter matrix} on a countable set $S$ is a symmetric  matrix $(m_{s,t})_{s,t\in S}$ with entries $m_{s,t} \in \mathbb{N} \cup\{\infty\}$ satisfying $m_{s,s}=1$ for all $s\in S$ and $m_{s,t}=m_{t,s}\ge2$ for all $s,t\in S$ with $s\neq t$. Each such matrix can be represented by its {\it Coxeter graph} $\Gamma$, which is the labelled simple graph with vertex set $S$ in which two vertices $s,t \in S$ are joined by an edge if $m_{s,t}\ge3$, and such an edge is labelled with $m_{s,t}$ if $m_{s,t}\ge 4$.
\par

Given elements $x,y$ of a group $G$ and an integer $m\ge1$,  we denote by $\text{Prod}_{R}(x,y,m)$ the word $\cdots yxy$ of length $m$ and by $\text{Prod}_{L}(x,y,m)$ the word $ xyx \cdots$ of length $m$.  Let $\Gamma$ be a Coxeter graph and $(m_{s,t})_{s,t\in S}$ be its Coxeter matrix.  Then, the {\it Artin group} $A[\Gamma]$ associated with $\Gamma$ is the group defined by the presentation
$$
A[\Gamma]=\Bigg\langle S ~\mid~ \text{Prod}_{R}(t,s,m_{s,t})=\text{Prod}_{R}(s,t,m_{s,t})~\text{for all}~s,t\in S~\text{with}~s\neq t~\text{and}~m_{s,t}<\infty \Bigg\rangle.
$$
Further, the {\it Coxeter group} $W[\Gamma]$ associated with $\Gamma$ is the quotient of $A[\Gamma]$ defined by the presentation
\begin{eqnarray*}
W[\Gamma] &=& \Bigg\langle S ~\mid~\text{Prod}_{R}(t,s,m_{s,t})=\text{Prod}_{R}(s,t,m_{s,t})~\text{for all}~s,t\in S~\text{with}~s\neq t~\text{and}~m_{s,t}<\infty, \\
&&  s^2=1~\text{for all}~s\in S~ \Bigg\rangle.
\end{eqnarray*}
We now recall the definition of virtual Artin groups due to Bellingeri, Paris, and Thiel \cite{MR4753773}.

\begin{definition}\label{def_virtual_artin_group}
Let $\Gamma$ be a Coxeter graph  with Coxeter matrix $(m_{s,t})_{s,t\in S}$. Let $\mathcal{S}=\{\sigma_s\mid s\in S\}$ and $\mathcal{T}=\{\tau_s\mid s\in S\}$ be two sets that are in one-to-one correspondence with $S$. The {\it virtual Artin group} $\text{VA}[\Gamma]$ associated with $\Gamma$ is the group defined by the presentation with generating set $\mathcal{S}\sqcup \mathcal{T}$ and defining relations:
\begin{enumerate}
\item $\text{Prod}_{R}(\sigma_t,\sigma_s,m_{s,t})=\text{Prod}_{R}(\sigma_s,\sigma_t,m_{s,t})$ for all $s,t\in S$ with $s\neq t$ and $m_{s,t} < \infty$,
\item $\text{Prod}_{R}(\tau_t,\tau_s,m_{s,t})=\text{Prod}_{R}(\tau_s,\tau_t,m_{s,t})$ for all $s,t\in S$ with $s\neq t$ and $m_{s,t} < \infty$, and $\tau_s^2=1$ for all $s\in S$,
\item $\text{Prod}_{R}(\tau_s,\tau_t,m_{s,t}-1)\sigma_s=\sigma_{u}\text{Prod}_{R}(\tau_s,\tau_t,m_{s,t}-1)$, where $u=s $ if $m_{s,t}$ is even and $u=t $ if $m_{s,t}$ is odd, for all $s,t\in S$ with $s\neq t$ and $m_{s,t} < \infty$.
\end{enumerate}
\end{definition}

For simplicity of notation, we will occasionally write $A[S]$, $W[S]$ and $VA[S]$ to denote  $A[\Gamma]$, $W[\Gamma]$ and $VA[\Gamma]$, respectively. Let $\Pi=\{\alpha_s\mid s\in S\}$ be a set in one-to-one correspondence with $S$, whose elements we refer to  as {\it simple roots}. Let $V$ be the real vector space having $\Pi$ as its basis. Let $\langle\cdot,\cdot\rangle:V\times V\to \mathbb{R}$ be the symmetric bilinear form defined on the basis by
$$
\langle \alpha_s,\alpha_t\rangle=\left\{\begin{array}{ll}
-2\cos(\pi/m_{s,t})&\text{if}~m_{s,t}<\infty,\\
-2&\text{if}~m_{s,t}=\infty.
\end{array}\right.
$$
This gives a faithful linear representation $$\rho: W[\Gamma]\hookrightarrow\GL(V),$$ called the {\it Tits representation} of $W[\Gamma]$, defined by
$$
\rho(s)(v)=v-\langle v,\alpha_s\rangle\alpha_s
$$
for $v\in V$ and $s\in S$. A direct check shows that 
$$\langle \beta, \gamma \rangle = \langle \rho(w)(\beta), \rho(w)(\gamma) \rangle$$
 for all $\beta, \gamma \in V$ and $w \in W[\Gamma]$. The set $\Phi[\Gamma]=\{\rho(w)(\alpha_s)\mid s\in S\text{ and }w\in W[\Gamma]\}$ is called the {\it root system} of $\Gamma$.  It is known that $\Phi[\Gamma]$ is finite if and only if $W[\Gamma]$ is finite (see \cite[\S 5.4]{MR1066460} and \cite{MR0647210}).   
 We say that $\Gamma$ or $A[\Gamma]$ or $W[\Gamma]$ or $VA[\Gamma]$ is {\it spherical} if the Coxeter group  $W[\Gamma]$ is finite. Further, it is called  {\it right-angled} if for each $s \ne t$, we have $m_{s, t}=2$ or $\infty$. 
\par
For each $\beta\in\Phi[\Gamma]$, let $r_\beta:V\to V$ be the linear reflection defined by $$r_\beta(v)=v-\langle v,\beta\rangle\beta$$
for all $v \in V$. By definition, we have $r_{\alpha_s}=\rho(s)$ and
$r_\beta=r_{-\beta}$ for all $s\in S$ and $\beta\in\Phi[\Gamma]$.  If $s\in S$ and $w\in W[\Gamma]$ are such that $\beta= \rho(w)(\alpha_s)$, then $r_\beta= \rho(wsw^{-1})$. Since $\rho$ is faithful, we sometimes identify $r_\beta$ with an element of $W[\Gamma]$ for each $\beta\in\Phi[\Gamma]$. 
\par

Let $\Gamma$ be a Coxeter graph  with Coxeter matrix $(m_{s,t})_{s,t\in S}$. There is a natural surjective group homomorphism $\pi_K: \mathrm{VA}[\Gamma] \rightarrow W[\Gamma]$ given by 
$$\pi_K(\sigma_s) =1 \quad \text{and} \quad   \pi_K(\tau_s)= s$$ 
for all $s \in S.$

 The kernel $KVA[\Gamma]$  of $\pi_K$ is called the {\it kure virtual Artin group}. The homomorphism $\pi_K$ admits the section $\iota_W: W[\Gamma] \rightarrow \mathrm{VA}[\Gamma]$ given by $\iota_W(s)=\tau_s$ for all $s \in S$. Hence, we have the semidirect product decomposition 
\begin{equation}\label{decomposition of VA Gamma}
\mathrm{VA}[\Gamma]=\mathrm{KVA}[\Gamma] \rtimes W[\Gamma].
\end{equation}
 We denote the usual action of $W[\Gamma]$ on $KVA[\Gamma]$ by 
\begin{equation}\label{conjugation action of coxeter group}
w\cdot g=\iota_W(w)\,g\,\iota_W(w)^{-1}
\end{equation}
 for $w\in W[\Gamma]$ and $g\in KVA[\Gamma]$.
\par 
Define a new Coxeter matrix $\widehat M=(\widehat m_{\beta,\gamma})_{\beta,\gamma\in\Phi[\Gamma]}$ as follows:
\begin{itemize}
\item[(a)] $\widehat m_{\beta,\beta}=1$ for all $\beta\in\Phi[\Gamma]$.
\item[(b)] Let $\beta,\gamma\in\Phi[\Gamma]$ such that $\beta\neq\gamma$. If there exist $w\in W[\Gamma]$ and $s,t\in S$ such that $\beta= \rho(w)(\alpha_s)$, $\gamma=\rho(w)(\alpha_t)$ and $m_{s,t}<\infty$, then $\widehat m_{\beta,\gamma}=m_{s,t}$.
\item[(c)]  $\widehat m_{\beta,\gamma}=\infty$ otherwise.
\end{itemize}
Note that, in (b),  the definition of $\widehat m_{\beta,\gamma}$ does not depend on the choice of $w$, $s$ and $t$ \cite[\S 2]{MR4753773}. For $\beta\in\Phi[\Gamma]$, if $s\in S$ and $w\in W[\Gamma]$ are such that $\beta=\rho(w)(\alpha_s)$, then we set 
\begin{equation}\label{defdeltabeta}
\delta_\beta :=w\cdot(\sigma_s)\in KVA[\Gamma].\end{equation}
The group  $KVA[\Gamma]$ is an Artin group with Artin generating set $\SK=\{\delta_\beta \mid \beta\in\Phi[\Gamma] \}$ and with Coxeter matrix $\widehat M$ \cite[Theorem 2.3]{MR4753773}.

Note that $w\cdot \delta_\beta=\delta_{\rho(w)(\beta)}$ for all $w\in W[\Gamma]$ and $\beta\in\Phi[\Gamma]$. Thus, $W[\Gamma]$ acts on $KVA[\Gamma]$ by permuting the Artin generators. In particular, for each root $\alpha$, the reflection $r_\alpha\in W[\Gamma]$ acts on $KVA[\Gamma]$ as the automorphism $\delta_\beta\mapsto\delta_{r_\alpha(\beta)}$, which is the conjugation by $\iota_W(r_\alpha)$.
\par
For a subset $\mathcal{X}\subseteq \SK$, we denote by $K[\mathcal{X}]$ the subgroup of $KVA[\Gamma]$ generated by $\mathcal{X}$. By a theorem of van der Lek \cite[Chapter II, Theorem 4.13(i)]{VDL}, $K[\mathcal{X}]$ is the Artin group on $\mathcal{X}$ whose Coxeter matrix is the restriction of $\widehat M$ to $\mathcal{X}$. Although van der Lek states this result for finitely many generators, the general case follows since each element and each relation involves only finitely many generators. We shall use these standard parabolic subgroups throughout without further comment. Throughout the paper, we write $\iota=\iota_W$, and $c_g$ denotes the inner automorphism $h\mapsto ghg^{-1}$.

The following observation is \cite[Remark 3.4]{KS-Aut}, and follows from the fact that all the coefficients of a root with respect to $\Pi$ have the same sign \cite[\S 5.4]{MR1066460}.

\begin{lemma}\label{rmk:infty}
Let $\alpha,\beta\in\Phi[\Gamma]$ be such that $r_\alpha(\beta)\neq\beta$. Then $\hat m_{\beta,r_\alpha(\beta)}=\infty$. In particular, $\hat m_{\beta,-\beta}=\infty$, so that $\delta_\beta$ and $\delta_{-\beta}$ generate a free subgroup of rank two of $KVA[\Gamma]$, for each root $\beta$.
\end{lemma}

\subsection{Automorphisms of virtual Artin groups}\label{subsec:prelim-aut}
For each Coxeter graph $\Gamma$, the assignment $\sigma_s\mapsto\sigma_s^{-1}$, $\tau_s\mapsto\tau_s$ $(s\in S)$ extends to an involutive automorphism $\zeta_\Gamma$ of $VA[\Gamma]$, called the \emph{mirror involution}. Further, $\zeta_\Gamma(\delta_\beta)=\delta_\beta^{-1}$ for each root $\beta$ \cite[Section 5]{KS-Aut}. Indeed, inverting both sides of an Artin relation gives the same relation for the inverses, and each mixed relation is of the form $w\sigma_sw^{-1}=\sigma_u$, where $w$ is a word in the $\tau$'s. Let $\Aut(\Gamma)$ denote the group of automorphisms of the labelled graph $\Gamma$. Each $\kappa\in\Aut(\Gamma)$ acts on $V$ by $\alpha_s\mapsto\alpha_{\kappa(s)}$, and preserves both $\Phi[\Gamma]$ and the bilinear form. Further, it induces the automorphism $w\mapsto\kappa w\kappa^{-1}$ of $W[\Gamma]$, which we also denote by $\kappa$. If $\Gamma$ is spherical, then we let $w_0$ denote the longest element of $W[\Gamma]$, and let $\kappa_0\in\Aut(\Gamma)$ be the opposition involution defined by $w_0(\alpha_s)=-\alpha_{\kappa_0(s)}$.

\begin{lemma}[{\cite[Lemma 5.6]{KS-Aut}}]\label{lem:graphaut}
Let $\Gamma$ be a Coxeter graph. Then the following assertions hold:
\begin{enumerate}
\item Every $\kappa\in\Aut(\Gamma)$ defines an automorphism $\tilde\kappa$ of $VA[\Gamma]$ by $\tilde\kappa(\sigma_s)=\sigma_{\kappa(s)}$ and $\tilde\kappa(\tau_s)=\tau_{\kappa(s)}$. It satisfies $\tilde\kappa(\delta_\beta)=\delta_{\kappa(\beta)}$, $\tilde\kappa\circ\iota_W=\iota_W\circ\kappa$ and $\pi_K\circ\tilde\kappa=\kappa\circ\pi_K$.
\item If $\Gamma$ is spherical and connected, then the assignment $\sigma_s\mapsto\tau_s\sigma_s\tau_s$, $\tau_s\mapsto\tau_s$ extends to an automorphism $\zeta_1$ of $VA[\Gamma]$, and $\zeta_1=c_{\iota_W(w_0)}\circ\tilde\kappa_0$.
\end{enumerate}
\end{lemma}

Although this lemma is stated in \cite{KS-Aut} for connected spherical $\Gamma$, the proof of (1) does not use these hypotheses. The following are the main results of \cite{KS-Aut} that we shall use.

\begin{theorem}[{\cite[Theorem 5.19]{KS-Aut}}]\label{thm:outer-spherical}
Let $\Gamma$ be one of $\B_n$ $(n\geq5)$, $\D_n$ $(n\geq5)$, $\E_6$, $\E_7$, $\E_8$. Then each automorphism of $VA[\Gamma]$ is of the form $c_g\circ\zeta_\Gamma^a\circ\tilde\kappa$ with $g\in VA[\Gamma]$, $a\in\{0,1\}$ and $\kappa\in\Aut(\Gamma)$, and $\Out(VA[\Gamma])\cong\mathbb{Z}_2\times\Aut(\Gamma)$. In particular, since $\Aut(\B_n)$ is trivial, for $n\geq5$ each automorphism of $VA[\B_n]$ is of the form $c_g$ or $c_g\circ\zeta_2$, where $\zeta_2:=\zeta_{\B_n}$, and $\Out(VA[\B_n])\cong\mathbb{Z}_2$.
\end{theorem}

For the virtual braid groups $VB_{n}=VA[\A_{n-1}]$, Bellingeri and Paris \cite[Corollary 2.5]{MR4117062} proved that $\Out(VB_n)\cong\mathbb{Z}_2\times\mathbb{Z}_2$ for $n\geq5$, and that it is generated by the classes of $\zeta_1$ and $\zeta_{\A_{n-1}}$.
\par

We also need Gavazzi's theorem on direct product decompositions. If $\Gamma$ has connected components $\Gamma_1,\dots,\Gamma_k$, then all relations between generators indexed by different components are commutation relations. Hence, $VA[\Gamma]=VA[\Gamma_1]\times\cdots\times VA[\Gamma_k]$. By \cite[Theorem 6.2]{MR5059913}, for each $\phi\in\Aut(VA[\Gamma])$, there is a permutation $\pi$ of $\{1,\dots,k\}$ such that $\phi(VA[\Gamma_i])=VA[\Gamma_{\pi(i)}]$ for all $i$.
\par
We also need the root system of type $\B_n$. Let $e_1,\dots,e_n$ be the standard basis of $\mathbb{R}^n$. With the normalisation $\langle\alpha_s,\alpha_s\rangle=2$, the simple roots are $\alpha_i=e_i-e_{i+1}$ $(1\le i\le n-1)$ and $\alpha_n=\sqrt2e_n$, and the root system is
$$\Phi[\B_n]=\{\pm(e_i\pm e_j)\mid 1\le i<j\le n\}\cup\{\pm\sqrt2e_i\mid 1\le i\le n\}.$$
Following the usual convention, the roots $\pm(e_i\pm e_j)$ are called \emph{long} roots and the roots $\pm\sqrt2e_i$ are called \emph{short} roots. Note that the long roots and the short roots form the two $W[\B_n]$-orbits in $\Phi[\B_n]$. By \cite[Remark 5.4]{KS-Aut}, for distinct roots $\beta\neq\pm\gamma$, the label $\hat m_{\beta,\gamma}$ lies in $\{2,3,4,\infty\}$. Further, it is $3$ only if both roots are long, it lies in $\{2,4,\infty\}$ whenever one of them is short, and it is $\infty$ if both are short.
\medskip

\subsection{Twisted virtual braid groups and their automorphisms}\label{subsec:prelim-tvb}

Twisted virtual braid groups are defined as follows \cite{MR4812005}.

\begin{definition}\label{defntvbn}
For each $n \ge 2$, the twisted virtual braid group $TVB_n$ is the group generated by $\sigma_1, \ldots, \sigma_{n-1}$, $\rho_1, \ldots, \rho_{n-1}$ and $r_1, \ldots, r_n$, with the following defining relations:
    \begin{align*}
        \sigma_i \sigma_j & = \sigma_j \sigma_i  & \text{ for } & |i-j| > 1, \\
        \sigma_i \sigma_{i+1} \sigma_i & = \sigma_{i+1} \sigma_i \sigma_{i+1} & \text{ for } & 1 \le i\le n-2, \\
        \rho_i^2 & = 1  & \text{ for } & 1\le i\le n-1, \\
        \rho_i \rho_j & = \rho_j \rho_i & \text{ for } & |i-j| > 1, \\
        \rho_i \rho_{i+1} \rho_i & = \rho_{i+1} \rho_i \rho_{i+1} & \text{ for } & 1 \le i \le n-2, \\
        \sigma_i \rho_j & =\rho_j \sigma_i &  \text{ for } & |i-j| >1, \\
        \rho_i \sigma_{i+1} \rho_i & = \rho_{i+1} \sigma_i \rho_{i+1} & \text{ for } & 1 \le i \le n-2, \\
        r_i^2 & = 1 & \text{ for } & 1 \le i \le n, \\
        r_i r_j & = r_j r_i   & \text{ for } & 1 \le  i,j\le n, \\
        r_j \rho_i & = \rho_i r_j & \text{ for } & j\neq i, i+1, \\
        \sigma_ir_j & = r_j\sigma_i & \text{ for } & j\neq i, i+1, \\
        r_{i+1} \rho_i & = \rho_{i} r_i & \text{ for } & 1 \le i\le n-1, \\
        \rho_{i} \sigma_i \rho_{i} & = r_{i+1} r_i \sigma_{i} r_i r_{i+1} & \text{ for } &  1 \le i \le n-1.
    \end{align*}
\end{definition}

The subgroup of $TVB_n$ generated by $\rho_1,\dots,\rho_{n-1},r_1,\dots,r_n$ is the group of signed permutations, which is isomorphic to $W[\B_n]$ via $\rho_i\mapsto b_i$ $(i\le n-1)$ and $r_n\mapsto b_n$, where $b_1,\dots,b_n$ are the standard generators of $W[\B_n]$. The kernel $KTVB_n$ of the homomorphism $TVB_n\to W[\B_n]$, which kills each $\sigma_i$ and is this isomorphism on the remaining generators, is called the \emph{kure subgroup} of $TVB_n$.

\begin{theorem}[{\cite[Theorem 6.16 and Proposition 6.18]{KS-Aut}}]\label{prop:tvbnvabn}
Let $n\geq2$. The assignment $\sigma_i\mapsto\sigma_i$, $\rho_i\mapsto\tau_i$ $(1\le i\le n-1)$, $r_n\mapsto\tau_n$ extends to an injective homomorphism $\Theta:TVB_n\to VA[\B_n]$, whose image $U$ is a retract of $VA[\B_n]$. Moreover, $\Theta(KTVB_n)=K_L:=K[\mathcal{L}_{\mathrm{long}}]$, where $\mathcal{L}_{\mathrm{long}}=\{\delta_\beta\mid\beta\text{ long}\}$, is the standard parabolic subgroup of $KVA[\B_n]$ generated by the $\delta_\beta$ with $\beta$ long, and $U=K_L\rtimes\iota_W(W[\B_n])$.
\end{theorem}

\begin{theorem}[{\cite[Theorem 6.20]{KS-Aut}}]\label{thm:TVBn-outer}
For each $n\geq 5$, $\Out(TVB_n)\cong\mathbb{Z}_2$, generated by the class of the automorphism $\zeta_2$ given by $\sigma_i\mapsto\sigma_i^{-1}$, $\rho_i\mapsto\rho_i$, $r_j\mapsto r_j$. Under the identification $TVB_n\cong U$ of Theorem~\ref{prop:tvbnvabn}, $\zeta_2$ is the restriction of $\zeta_{\B_n}$ to $U$.
\end{theorem}

\medskip

\section{Tools from twisted conjugacy}\label{sec:tools}

We begin with the definition of twisted conjugacy.

\begin{definition}
Let $G$ be a group and $\phi$ an automorphism of $G$. Two elements $x, y \in G$ are said to be $\phi$-twisted conjugate, denoted by $x \sim_\phi y$, if $y = gx\phi(g)^{-1}$ for some $g\in G$.   The resulting equivalence classes are called {\it $\phi$-twisted conjugacy classes}, and we denote such a class by $C_\phi(x)$.
\end{definition}
\begin{definition}
Let $G$ be a group and $\phi \in \Aut(G)$. The {\it Reidemeister number} of $\phi$, denoted by $R(\phi)$, is the number of $\phi$-twisted conjugacy classes in $G$. The group $G$ is said to have the {\it $R_\infty$-property} if $R(\phi)$ is infinite for each automorphism $\phi$ of $G$.
\end{definition}

The following result is well-known \cite[Corollary 3.2]{MR2399650}.

\begin{lemma} \label{lem:autinn}
Let $G$ be a group, $\phi \in \Aut(G)$ and $g \in G$. Then $R(\phi \, c_g) = R(\phi)$, where $c_g$ is the inner automorphism induced by $g$. In particular, $R(c_g)$ is the number of conjugacy classes in $G$.
\end{lemma}

The next lemma is also well-known, and follows from the fact that $\psi$ maps $\phi$-twisted conjugacy classes onto $\bar\phi$-twisted conjugacy classes \cite[Lemma 1.1(1)]{MR2561194}.

\begin{lemma}\label{lemma:R1}
Let $\psi: G\to H$ be a surjective group homomorphism, $\phi\in \Aut(G)$ and $\bar{\phi}\in\Aut(H)$ with $\psi\circ\phi=\bar{\phi}\circ\psi$. Then $R(\phi)\geq R(\bar{\phi})$. In particular, if $R(\bar\phi)=\infty$, then $R(\phi)=\infty$.
\end{lemma}

The following lemma is standard. We include a proof since we could not locate it in the literature in this form.

\begin{lemma}\label{lemma:R2}
Let $G$ be a group, $\phi\in\Aut(G)$, and $H\le G$ a subgroup of finite index $m$ such that $\phi(H)=H$. Then $$R(\phi|_H)\leq m\, R(\phi).$$
In particular, if $R(\phi|_H)=\infty$, then $R(\phi)=\infty$.
\end{lemma}

\begin{proof}
Let $G=\bigsqcup_{k=1}^m Ht_k$. For $h\in H$ and $1\le k\le m$, we set $h_k:=t_k\,h\,\phi(t_k)^{-1}$. By the definition of $\phi$-twisted conjugacy, we have $h_k\in C_\phi(h)$. We claim that
$$
C_\phi(h)\cap H =\bigcup_{\substack{1\le k\le m\\ h_k\in H}}C_{\phi|_H}(h_k)
$$
for each $h\in H$. Let $h'\in C_\phi(h)\cap H$. Then $h'=gh\phi(g)^{-1}$ for some $g\in G$. Writing $g=h_0t_k$ with $h_0\in H$, we obtain $h'=h_0 h_k \phi(h_0)^{-1}$. This gives $h_k \in H$ and $h'\in C_{\phi|_H}(h_k)$.

Conversely, let $h'' \in C_{\phi|_H}(h_k)$ for some $k$ with $h_k \in H$. Since $h_k \in C_\phi(h)$, by transitivity, we have $h'' \in C_\phi(h)$. Further, since $h_k \in H$, we have $h'' \in C_{\phi|_H}(h_k) \subset H$, which proves the claim.

Now, let $C_\phi(x_1),C_\phi(x_2),\dots$ be all the distinct $\phi$-twisted conjugacy classes of $G$ that meet $H$, where $x_i\in H$, and let $r\le R(\phi)$ be their number (possibly infinite). Then $H=\sqcup_i (C_\phi(x_i)\cap H)$. By the claim, each $C_\phi(x_i)\cap H$ is a union of at most $m$ classes $C_{\phi|_H}(\cdot)$. Hence, $R(\phi|_H)\leq m r\leq m R(\phi)$. In particular, if $R(\phi|_H)=\infty$, then $R(\phi)=\infty$, since $m<\infty$. This completes the proof.
\end{proof}
In view of Lemma~\ref{lemma:R1}, if $N$ is a characteristic subgroup of $G$ such that $G/N$ has the $R_\infty$-property, then $G$ also has the $R_\infty$-property.

\begin{lemma}\label{lem:Rinf-cyclic}
Let $G=G_1\times\cdots\times G_r$ and let $\phi\in\Aut(G)$ satisfy $\phi(G_j)=G_{j+1}$ for $1\le j\le r$, with indices modulo $r$. Then $R(\phi)=R(\psi)$, where $\psi=\phi^r|_{G_1}\in\Aut(G_1)$.
\end{lemma}

\begin{proof}
We write $\phi(x_1,\dots,x_r)=(\phi_r(x_r),\phi_1(x_1),\dots,\phi_{r-1}(x_{r-1}))$, where $\phi_j:G_j\to G_{j+1}$ are isomorphisms, so that $\psi=\phi_r\phi_{r-1}\cdots\phi_1$. For $g=(g_1,\dots,g_r)$, the $j$-th coordinate of $g\,x\,\phi(g)^{-1}$ is $g_jx_j\phi_{j-1}(g_{j-1})^{-1}$, where $\phi_0=\phi_r$ and $g_0=g_r$. Given $x$, we set $g_1=1$ and $g_j=\phi_{j-1}(g_{j-1})x_j^{-1}$ for $2\le j\le r$. Then $g\,x\,\phi(g)^{-1}=(y,1,\dots,1)$ for some $y\in G_1$. Thus, each $\phi$-twisted conjugacy class meets $G_1\times1$. If $(y',1,\dots,1)=g\,(y,1,\dots,1)\,\phi(g)^{-1}$, then $g_j=\phi_{j-1}(g_{j-1})$ for $j\geq2$. This gives $g_r=\phi_{r-1}\cdots\phi_1(g_1)$ and $y'=g_1\,y\,\psi(g_1)^{-1}$. Conversely, each $g_1\in G_1$ arises in this way. Hence, the map $(y,1,\dots,1)\mapsto y$ induces a bijection between the $\phi$-twisted conjugacy classes of $G$ and the $\psi$-twisted conjugacy classes of $G_1$.
\end{proof}

Let $L=\mathbb{Z}_2\wr\mathbb{Z}$ be the lamplighter group. We write $L=B\rtimes\langle a\rangle$, where $B=\mathbb{F}_2[t^{\pm1}]$ is written additively and $a$ acts on $B$ by multiplication by $t$. Note that $L$ has the presentation $\langle a,e\mid e^2=1,\ [e,a^kea^{-k}]=1\ (k\in\mathbb{Z})\rangle$, where $e=1\in B$. The following lemma is a special case of a theorem of Gon\c{c}alves and Wong \cite[Theorem 3.7]{MR2274719}, which states that $\mathbb{Z}_n\wr\mathbb{Z}$ has the $R_\infty$-property if and only if $2$ or $3$ divides $n$. 

\begin{lemma}\label{lem:Rinf-lamplighter}
The lamplighter group $L=\mathbb{Z}_2\wr\mathbb{Z}$ has the $R_\infty$-property.
\end{lemma}

\section{The \texorpdfstring{$R_\infty$}{R-infinity}-property for $VA[\B_n]$ and $TVB_n$ }\label{sec:Bn}

Recall the mirror involution $\zeta_\Gamma$ of $VA[\Gamma]$ from Section~\ref{subsec:prelim-aut}. The following proposition explains why the identity automorphism and the mirror involution have infinite Reidemeister numbers on the semidirect products $K[\mathcal{X}]\rtimes\iota_W(W[\Gamma])$. These semidirect products include $VA[\Gamma]$ and, for $\Gamma=\B_n$, the twisted virtual braid group.

\begin{proposition}\label{prop:Rinv}
Let $\Gamma$ be a spherical Coxeter graph with at least one vertex, let $X\subseteq\Phi[\Gamma]$ be a non-empty $W[\Gamma]$-invariant set, let $\mathcal{X}=\{\delta_\beta\mid\beta\in X\}$, and let $G_X=K[\mathcal{X}]\rtimes\iota(W[\Gamma])\le VA[\Gamma]$. Then $G_X$ is invariant under $\zeta_\Gamma$, and both $R(\id_{G_X})$ and $R(\zeta_\Gamma|_{G_X})$ are infinite.
\end{proposition}
\begin{proof}
Since $\zeta_\Gamma(\delta_\beta)=\delta_\beta^{-1}$ and $\zeta_\Gamma\circ\iota=\iota$, the group $G_X$ is $\zeta_\Gamma$-invariant. Since the Artin relations are homogeneous, the map $\delta_\beta\mapsto1$ defines a homomorphism $K[\mathcal{X}]\to\mathbb{Z}$. This homomorphism is $W[\Gamma]$-invariant, and hence extends to a surjection $G_X\to\mathbb{Z}$ that is trivial on $\iota(W[\Gamma])$. Since a group that maps onto $\mathbb{Z}$ has infinitely many conjugacy classes, we obtain $R(\id_{G_X})=\infty$.

Let $N$ be the normal closure of $\{\delta_\beta^2\mid \beta\in X\}$ in $G_X$. Note that $N$ is contained in $K[\mathcal{X}]$ and is $\zeta_\Gamma$-invariant. Since $X$ is $W[\Gamma]$-invariant, $N$ is also the normal closure of these squares in $K[\mathcal{X}]$. Hence, $Q=G_X/N\cong W_X\rtimes W[\Gamma]$, where $W_X$ is the Coxeter group on $\mathcal{X}$ with Coxeter matrix $\widehat M|_{\mathcal{X}}$. The automorphism of $Q$ induced by $\zeta_\Gamma$ is the identity, since $\delta_\beta^{-1}=\delta_\beta$ in $Q$. By Lemma~\ref{lemma:R1}, we have $R(\zeta_\Gamma|_{G_X})\geq R(\id_Q)$, which is the number of conjugacy classes of $Q$. The Coxeter group $W_X$ is finitely generated (since $\Phi[\Gamma]$ is finite). Further, it is infinite, since it contains the parabolic subgroup $\langle\delta_\beta,\delta_{-\beta}\rangle\cong\mathbb{Z}_2*\mathbb{Z}_2$ by Lemma~\ref{rmk:infty}. By \cite{MR1470091}, $W_X$ has a finite-index subgroup $H$ that surjects onto $\mathbb{Z}$, and hence $H$ has infinitely many conjugacy classes. Since $H$ has finite index in $W_X$ and $W_X$ has index $|W[\Gamma]|<\infty$ in $Q$, it follows that $H$ has finite index in $Q$. Now, Lemma~\ref{lemma:R2} (with $\phi=\id_{Q}$) shows that $Q$ has infinitely many conjugacy classes, and the proof is complete.
\end{proof}

\begin{theorem}\label{thm:Rinfty}
For each $n\geq 5$, the virtual Artin group $VA[\B_n]$ of type $\B_n$ and the twisted virtual braid group $TVB_n$ have the $R_\infty$-property.
\end{theorem}

\begin{proof}
Let $G$ be either $VA[\B_n]$ or $TVB_n$. In view of Theorems~\ref{thm:outer-spherical} and~\ref{thm:TVBn-outer} and Lemma~\ref{lem:autinn}, each automorphism of $G$ is of the form $c_g$ or $\zeta_2 c_g$ for some $g\in G$. Thus, it suffices to prove that $R(\id_G)=\infty$ and $R(\zeta_2)=\infty$. This follows from Proposition~\ref{prop:Rinv} by taking $X=\Phi[\B_n]$ for $G=VA[\B_n]$, and by taking $X$ to be the set of long roots for $G=TVB_n\cong U$ (Theorem~\ref{prop:tvbnvabn}). Note that, in both cases, we have $\zeta_2=\zeta_{\B_n}|_G$.
\end{proof}

For $n=2$, we use the lamplighter group in place of the outer automorphism group, and prove the following result.

\begin{proposition}\label{prop:Rinf-TVB2}
The twisted virtual braid group $TVB_2$ has the $R_\infty$-property.
\end{proposition}

\begin{proof}
For $n=2$, the defining relations of Definition~\ref{defntvbn} reduce to $\rho_1^2=r_1^2=r_2^2=1$, $r_1r_2=r_2r_1$, $r_2\rho_1=\rho_1r_1$ and $\rho_1\sigma_1\rho_1=r_2r_1\sigma_1r_1r_2$. Let $T$ be the normal closure of $\{\rho_1,r_1,r_2\}$. Since $TVB_2/T=\langle\sigma_1\rangle\cong\mathbb{Z}$ is torsion-free, $T$ is the subgroup generated by all elements of finite order. Thus, both $T$ and $[T,T]$ are characteristic. Let $G=TVB_2/[T,T]$ and $E=T/[T,T]$, where $E$ is written additively. Then $E$ is an elementary abelian $2$-group, and is a module over $\mathbb{F}_2[t^{\pm1}]$ with $t$ acting by conjugation by $\bar\sigma_1$. Further, $E$ is generated as a module by $\bar\rho_1,\bar r_1,\bar r_2$. The relation $r_2=\rho_1r_1\rho_1$ gives $\bar r_2=\bar r_1$, and the relation $\rho_1\sigma_1\rho_1\sigma_1^{-1}=r_2r_1\cdot\sigma_1r_1r_2\sigma_1^{-1}$ gives $(1+t)\bar\rho_1=(1+t)(\bar r_1+\bar r_2)=0$. Since $G/E\cong\mathbb{Z}$, the elements of finite order of $G$ are precisely those of $E$. Consequently, each automorphism of $G$ preserves $E$ and acts on it semilinearly with respect to $t\mapsto t^{\pm1}$. Hence, it preserves the torsion submodule $E_{\mathrm{tor}}=\{x\in E\mid fx=0\text{ for some } 0\neq f\in\mathbb{F}_2[t^{\pm1}]\}$, which is therefore characteristic in $G$.
\par

The assignment $\sigma_1\mapsto a$, $\rho_1\mapsto1$, $r_1,r_2\mapsto e$ respects the defining relations above, and hence defines a surjection $TVB_2\to L$. Since the image of $T$ is the abelian group $B$, this surjection kills $[T,T]$. The induced map $E\to B$ sends $\bar\rho_1\mapsto0$ and $\bar r_1\mapsto1$. Since $E=\mathbb{F}_2[t^{\pm1}]\bar\rho_1+\mathbb{F}_2[t^{\pm1}]\bar r_1$ with $(1+t)\bar\rho_1=0$, and $B$ is a free module, the kernel of $E\to B$ is precisely $E_{\mathrm{tor}}$. Hence, the surjection $TVB_2\to L$ has characteristic kernel, and the result follows from Lemmas~\ref{lem:Rinf-lamplighter} and~\ref{lemma:R1}.
\end{proof}
\medskip

\section{The \texorpdfstring{$R_\infty$}{R-infinity}-property for virtual Artin groups}\label{sec:Rinfty}

In this section, we address the question \cite[Question 4.3]{DKNS} as to which virtual Artin groups have the $R_\infty$-property. We combine three kinds of arguments, namely, characteristic quotients that exist for each Coxeter graph and do not require any knowledge of $\Aut(VA[\Gamma])$, the computation of outer automorphism groups in \cite{KS-Aut} (Theorem~\ref{thm:outer-spherical}), and some recent results on twisted conjugacy in Artin and Coxeter groups. Throughout this section, $\Gamma$ is a \emph{finite} Coxeter graph with vertex set $S\neq\emptyset$.

We recall the notation from the introduction. Let $\Gamma_{\odd}$ be the graph with vertex set $S$ in which $s\neq t$ are joined by an edge if and only if $m_{s,t}$ is odd. The connected components of $\Gamma_{\odd}$ are called the \emph{odd components} of $\Gamma$. We say that $\Gamma$ is \emph{odd-complete} if $m_{s,t}\in\{3,5,7,\dots\}\cup\{\infty\}$ for all $s\neq t$. Equivalently, $\Gamma$ has no pair of distinct vertices with $m_{s,t}$ even, where we recall that $m_{s,t}=2$ for non-adjacent vertices. The \emph{odd contraction} $\bar\Gamma$ of $\Gamma$, which is an even Coxeter graph whose vertices are the odd components of $\Gamma$, is introduced in Definition~\ref{def:oddcontraction}. Further, we say that $\Gamma$ \emph{splits along $\infty$} if $S=S_1\sqcup S_2$ with $S_1,S_2\neq\emptyset$ and $m_{s,t}=\infty$ for all $s\in S_1$, $t\in S_2$.

\begin{theorem}\label{thm:Rinf-main}
Let $\Gamma$ be a finite Coxeter graph with at least one vertex. Then $VA[\Gamma]$ has the $R_\infty$-property if at least one connected component $\Gamma_0$ of $\Gamma$ satisfies one of the following conditions.
\begin{enumerate}
\item $\Gamma_0$ has exactly one vertex, or $\Gamma_0$ splits along $\infty$.
\item The Artin group $A[\bar\Gamma_0]$ of the odd contraction of $\Gamma_0$ is torsion-free and has the $R_\infty$-property. This holds, for instance, if $A[\bar\Gamma_0]$ is a non-abelian right-angled Artin group, if $\bar\Gamma_0=I_2(2k)$ with $k\geq2$, if $\bar\Gamma_0=\tilde{\mathcal C}_2$, or if $\bar\Gamma_0$ has at least two vertices and $\bar m_{s,t}$ is finite and at least $4$ for all distinct vertices $s,t$.
\item $\Gamma_0$ is odd-complete and $(\Gamma_0)_{\odd}$ is connected; for instance, $\Gamma_0=I_2(m)$ with $m\geq3$ odd, or $\Gamma_0=\tilde\A_2$.
\item $\Gamma_0$ is one of $\A_n$ $(n\geq1)$, $\B_n$ $(n\geq5)$, $\D_n$ $(n\geq5)$, $\E_6$, $\E_7$, $\E_8$.
\end{enumerate}
\end{theorem}

Case (1) of the preceding theorem is Proposition~\ref{prop:Rinf-freeproduct}, case (2) is Theorem~\ref{thm:Rinf-oddcontraction}, case (3) is Theorem~\ref{thm:Rinf-lamplighter}, and case (4) is Theorem~\ref{thm:Rinfty} for $\B_n$ and Theorem~\ref{thm:Rinf-outer} for the remaining types. For $\A_n$, case (4) is due to Dekimpe, Gon\c{c}alves, and Ocampo \cite{MR4797462}. The passage from a component to $\Gamma$ is Proposition~\ref{prop:Rinf-products}. Combining these results with the classification of spherical and affine Coxeter graphs, we obtain the following corollary.

\begin{corollary}\label{cor:Rinf-spherical}
The following assertions hold:
\begin{enumerate}
\item Let $\Gamma$ be spherical. Then $VA[\Gamma]$ has the $R_\infty$-property, unless possibly each connected component of $\Gamma$ is one of $\B_3$, $\B_4$, $\D_4$, $\mathcal{F}_4$, $\mathcal{H}_3$, $\mathcal{H}_4$. In particular, $VA[I_2(m)]$ has the $R_\infty$-property for each $m\geq2$, and $VA[\B_n]$ has the $R_\infty$-property for $n=2$ and $n\geq 5$.
\item Every right-angled virtual Artin group has the $R_\infty$-property \cite[Theorem 4.2]{DKNS}.
\item $VA[\tilde\A_1]$, $VA[\tilde\A_2]$ and $VA[\tilde{\mathcal C}_2]$ have the $R_\infty$-property.
\end{enumerate}
\end{corollary}

\begin{proof}
(1) The connected spherical graphs that are not listed in Theorem~\ref{thm:Rinf-main}(4) are $\B_3$, $\B_4$, $\D_4$, $\mathcal{F}_4$, $\mathcal{H}_3$, $\mathcal{H}_4$ and $I_2(m)$ with $m\geq4$ (recall that $I_2(3)=\A_2$, $I_2(4)=\B_2$ and $I_2(6)=\mathcal{G}_2$). If $m$ is odd, then $I_2(m)$ is odd-complete with connected odd graph, and hence Theorem~\ref{thm:Rinf-main}(3) applies. If $m=2k$ is even, then $I_2(m)$ has two odd components joined by an edge with label $2k$. Thus, $\overline{I_2(2k)}=I_2(2k)$, and Theorem~\ref{thm:Rinf-main}(2) applies. Finally, each connected component of $I_2(2)=\A_1\sqcup\A_1$ has exactly one vertex, and hence $I_2(2)$ is covered by Theorem~\ref{thm:Rinf-main}(1).
\par
(2) If $\Gamma$ is right-angled, then $\Gamma_{\odd}$ has no edges and $\bar\Gamma=\Gamma$. Thus, $A[\bar\Gamma]$ is the right-angled Artin group in which the generators corresponding to $s\neq t$ commute if and only if $m_{s,t}=2$. If some $m_{s,t}=\infty$, then $s$ and $t$ lie in the same connected component $\Gamma_0$ of $\Gamma$, the group $A[\bar\Gamma_0]=A[\Gamma_0]$ is a non-abelian right-angled Artin group, and Theorem~\ref{thm:Rinf-main}(2) applies to $\Gamma_0$. Otherwise, each component is a single vertex, and Theorem~\ref{thm:Rinf-main}(1) applies.
\par

(3) Note that $\tilde\A_1=I_2(\infty)$ splits along $\infty$, and $\tilde\A_2$ is the triangle with all labels $3$, which is odd-complete. Further, $\tilde{\mathcal C}_2$ is the path with labels $4,4$, which is even, and hence $\bar\Gamma=\Gamma$ (Example~\ref{ex:oddcontraction}), so that Theorem~\ref{thm:Rinf-main}(2) applies.
\end{proof}

Proposition~\ref{prop:Rinf-graphaut} below reduces the remaining spherical cases of Corollary~\ref{cor:Rinf-spherical}(1) to the computation of $\Out(VA[\Gamma])$.
\medskip

\subsection{Reduction to connected graphs and free product splittings}\label{subsec:Rinf-reduction}

Recall from Section \ref{subsec:prelim-aut} that if $\Gamma_1,\dots,\Gamma_k$ are the connected components of $\Gamma$, then $VA[\Gamma]=VA[\Gamma_1]\times\cdots\times VA[\Gamma_k]$.

\begin{proposition}\label{prop:Rinf-products}
Let $\Gamma$ be a finite Coxeter graph with connected components $\Gamma_1,\dots,\Gamma_k$. Then $VA[\Gamma]$ has the $R_\infty$-property if and only if $VA[\Gamma_i]$ has the $R_\infty$-property for at least one $i$.
\end{proposition}

\begin{proof}
Let $G_i=VA[\Gamma_i]$ for each $i$. Let $\phi\in\Aut(VA[\Gamma])$, and let $\pi$ be the permutation given by Gavazzi's theorem (Section~\ref{subsec:prelim-aut}), so that $\phi(G_i)=G_{\pi(i)}$ for all $i$. For each cycle $C$ of $\pi$, the product $G_C=\prod_{i\in C}G_i$ is $\phi$-invariant. Further, $VA[\Gamma]=\prod_CG_C$ and $\phi=\prod_C\phi|_{G_C}$. Since twisted conjugacy is computed coordinatewise, we have $R(\phi)=\prod_CR(\phi|_{G_C})$. By Lemma~\ref{lem:Rinf-cyclic}, $R(\phi|_{G_C})=R(\psi_C)$ for some automorphism $\psi_C$ of $G_i$, where $i$ is any element of $C$.

Suppose that $G_{i_0}$ has the $R_\infty$-property, and let $C$ be the cycle containing $i_0$. Then $R(\phi)\geq R(\psi_C)=\infty$. Conversely, suppose that no $G_i$ has the $R_\infty$-property. Then we can choose $\psi_i\in\Aut(G_i)$ with $R(\psi_i)<\infty$ for each $i$, and the automorphism $\phi=\psi_1\times\cdots\times\psi_k$ satisfies $R(\phi)=\prod_iR(\psi_i)<\infty$. This completes the proof.
\end{proof}

\begin{proposition}\label{prop:Rinf-freeproduct}
Suppose that $\Gamma$ has exactly one vertex or splits along $\infty$. Then $VA[\Gamma]$ has the $R_\infty$-property.
\end{proposition}

\begin{proof}
If $\Gamma$ has exactly one vertex, then $VA[\Gamma]=\langle\sigma\rangle*\langle\tau\rangle\cong\mathbb{Z}*\mathbb{Z}_2$. Suppose that $S=S_1\sqcup S_2$ with $m_{s,t}=\infty$ for $s\in S_1$, $t\in S_2$. Then no defining relation of $VA[\Gamma]$ involves generators indexed by both $S_1$ and $S_2$. Thus, $VA[\Gamma]=VA[\Gamma_{S_1}]*VA[\Gamma_{S_2}]$, where $\Gamma_{S_i}$ is the full subgraph on $S_i$. In both cases, $VA[\Gamma]$ is a finitely presented free product of two non-trivial groups, not both of order two, and hence has infinitely many ends \cite[Theorem 6.1, Corollary 5.9 and Theorem 5.12]{MR0564422}.  By a result of Fournier-Facio, Iveson, Martino, Sgobbi, and Wong \cite[Theorem 5.1.18]{MR5047846}, each finitely presented group with infinitely many ends has the $R_\infty$-property, and the proof is complete.
\end{proof}

\subsection{The torsion quotient and the odd contraction}\label{subsec:Rinf-oddcontraction}

Let $T[\Gamma]$ denote the normal closure of $\{\tau_s\mid s\in S\}$ in $VA[\Gamma]$. In this subsection, we identify the quotient $VA[\Gamma]/T[\Gamma]$ with an even Artin group.

\begin{definition}\label{def:oddcontraction}
Let $C_1,\dots,C_c$ be the odd components of $\Gamma$. For $i\neq j$, each $m_{s,t}$ with $s\in C_i$ and $t\in C_j$ is even or $\infty$. Put
\[
\bar m_{i,j}=\begin{cases}2\gcd\bigl\{\tfrac{m_{s,t}}{2}\ \bigm|\ s\in C_i,\ t\in C_j,\ m_{s,t}<\infty\bigr\} & \text{if some } m_{s,t}\ (s\in C_i,\ t\in C_j) \text{ is finite},\\ \infty&\text{otherwise.}\end{cases}
\]
The \emph{odd contraction} $\bar\Gamma$ of $\Gamma$ is the Coxeter graph on $\{C_1,\dots,C_c\}$ with Coxeter matrix $(\bar m_{i,j})$. It is even, that is, all its finite labels are even. Note that $\bar m_{i,j}=2$ as soon as some $s\in C_i$ and $t\in C_j$ are not adjacent in $\Gamma$.
\end{definition}

\begin{example}\label{ex:oddcontraction}
We describe $\bar\Gamma$ and $A[\bar\Gamma]$ for some familiar Coxeter graphs.
\begin{enumerate}
\item If $\Gamma$ is even (all finite $m_{s,t}$ with $s\neq t$ are even), then the odd components are the vertices and $\bar\Gamma=\Gamma$. This applies to right-angled graphs, to $I_2(2k)$ and to $\tilde{\mathcal C}_2$.

\item If $\Gamma_{\odd}$ is connected, for instance if $\Gamma$ is connected and simply laced, or $\Gamma\in\{\mathcal{H}_3,\mathcal{H}_4,I_2(m)\ (m \text{ odd})\}$, then $\bar\Gamma$ has one vertex and $A[\bar\Gamma]=\mathbb{Z}$.

\item For $\B_n$ $(n\geq3)$ and $\mathcal{F}_4$ there are two odd components; they contain a non-adjacent pair, so $A[\bar\Gamma]=\mathbb{Z}^2$. For $\B_2=I_2(4)$ we get $A[\bar\Gamma]=A[I_2(4)]$.
\end{enumerate}
\end{example}

\begin{lemma}\label{lem:Rinf-gcd}
Let $x,y$ be elements of a group and let $k,l\geq1$. Then $(xy)^k=(yx)^k$ and $(xy)^l=(yx)^l$ hold if and only if $(xy)^d=(yx)^d$ holds, where $d=\gcd(k,l)$.
\end{lemma}

\begin{proof}
Let $z=yx$. Then $xy=xzx^{-1}$, and hence $(xy)^n=(yx)^n$ if and only if $x$ commutes with $z^n$. Note that the set of all $n\in\mathbb{Z}$ such that $x$ commutes with $z^n$ is a subgroup of $\mathbb{Z}$, and it contains both $k$ and $l$ if and only if it contains $d$.
\end{proof}

\begin{proposition}\label{prop:Rinf-VAmodT}
The assignment $\sigma_s\mapsto x_i$ for $s\in C_i$, and $\tau_s\mapsto1$, induces an isomorphism $VA[\Gamma]/T[\Gamma]\cong A[\bar\Gamma]$, where $x_1,\dots,x_c$ are the standard generators of $A[\bar\Gamma]$. If $A[\bar\Gamma]$ is torsion-free, then $T[\Gamma]$ is the subgroup generated by all elements of finite order of $VA[\Gamma]$; in particular, it is a characteristic subgroup.
\end{proposition}

\begin{proof}
We obtain a presentation of $VA[\Gamma]/T[\Gamma]$ from Definition~\ref{def_virtual_artin_group} by setting $\tau_s=1$. Then the relations (2) disappear, and the relation (3) for $s,t$ becomes $\sigma_s=\sigma_u$. The latter relation is trivial if $m_{s,t}$ is even, and reads $\sigma_s=\sigma_t$ if $m_{s,t}$ is odd. Thus, $VA[\Gamma]/T[\Gamma]$ is the quotient of $A[\Gamma]$ by the relations $\sigma_s=\sigma_t$ for $m_{s,t}$ odd. Hence, it is generated by elements $x_1,\dots,x_c$ with $\sigma_s=x_i$ for $s\in C_i$, subject to the relations (1) rewritten in terms of the $x_i$. If $s,t$ lie in the same odd component, then the relation (1) becomes $x_i^{m_{s,t}}=x_i^{m_{s,t}}$, which is trivial. If $s\in C_i$, $t\in C_j$ with $i\neq j$ and $m_{s,t}=2k<\infty$, then it becomes $(x_ix_j)^k=(x_jx_i)^k$. By Lemma~\ref{lem:Rinf-gcd}, for fixed $i\neq j$, the set of these relations is equivalent to the single relation $(x_ix_j)^{\bar m_{i,j}/2}=(x_jx_i)^{\bar m_{i,j}/2}$, and there is no relation if $\bar m_{i,j}=\infty$. This is precisely the standard presentation of $A[\bar\Gamma]$.

Since each $\tau_s$ has order $2$, the subgroup $T[\Gamma]$ is contained in the subgroup $\mathrm{Tor}$ generated by all elements of finite order. If $A[\bar\Gamma]$ is torsion-free, then each element of finite order maps trivially to $VA[\Gamma]/T[\Gamma]$, and hence $\mathrm{Tor}\subseteq T[\Gamma]$. Since $\mathrm{Tor}$ is characteristic, so is $T[\Gamma]$.
\end{proof}

Note that torsion-freeness of $A[\bar\Gamma]$ is the only obstruction here. It is conjectured that all Artin groups are torsion-free, and this is known if $\bar\Gamma$ is spherical, of FC type or of dimension at most $2$ \cite{MR1303028}, or affine \cite{MR4243019}. In particular, it holds if $\bar\Gamma$ has at most three vertices, or is right-angled, or if $\bar m_{s,t}\geq4$ for all distinct vertices $s,t$ (in which case $A[\bar\Gamma]$ has dimension at most $2$).

\begin{theorem}\label{thm:Rinf-oddcontraction}
If $A[\bar\Gamma]$ is torsion-free and has the $R_\infty$-property, then $VA[\Gamma]$ has the $R_\infty$-property. This applies in each of the following cases:
\begin{enumerate}
\item $\bar\Gamma$ is right-angled and has a label $\infty$; this holds, for instance, if $\Gamma$ is right-angled and has a label $\infty$.
\item $\bar\Gamma=I_2(2k)$ with $k\geq2$; this holds, for instance, if $\Gamma=I_2(2k)$.
\item $\bar\Gamma=\tilde{\mathcal{C}}_2$; this holds, for instance, if $\Gamma=\tilde{\mathcal C}_2$.
\item $\bar\Gamma$ has at least two vertices and $\bar m_{s,t}$ is finite and at least $4$ for all distinct vertices $s,t$ (so $\bar\Gamma$ is a complete graph); this holds, for instance, if $\Gamma$ is even with at least two vertices and $m_{s,t}$ is finite and at least $4$ for all $s\neq t$.
\end{enumerate}
\end{theorem}

\begin{proof}
By Proposition~\ref{prop:Rinf-VAmodT}, $T[\Gamma]$ is characteristic and $VA[\Gamma]/T[\Gamma]\cong A[\bar\Gamma]$. Thus, the first assertion follows from Lemma~\ref{lemma:R1}. In each of the cases (1)--(4), $A[\bar\Gamma]$ is torsion-free by the discussion preceding the theorem. In case (1), $A[\bar\Gamma]$ is a non-abelian right-angled Artin group, which has the $R_\infty$-property by a result of Witdouck \cite{Witdouck}, proving a conjecture of Dekimpe and Senden \cite{MR4229464}. In cases (2) and (3), $A[\bar\Gamma]$ is either a dihedral Artin group or the affine Artin group of type $\tilde{\mathcal C}_2$, and these groups have the $R_\infty$-property by a result of Calvez and Soroko \cite{MR4504121}. In case (4), $A[\bar\Gamma]$ is a large-type, free-of-infinity Artin group of rank at least two, which has the $R_\infty$-property by Soroko \cite[Corollary 3]{Soroko-LP}. For hyperbolic type, this is due to Soroko and Vaskou \cite{SV24}.
\end{proof}

\subsection{A lamplighter quotient}\label{subsec:Rinf-lamplighter}

If $\Gamma_{\odd}$ is connected, then we can push the torsion quotient one step further and consider the quotient $VA[\Gamma]/[T[\Gamma],T[\Gamma]]$. As before, let $L=\mathbb{Z}_2\wr\mathbb{Z}=B\rtimes\langle a\rangle$ be the lamplighter group with the notation of Section~\ref{sec:tools}.
\begin{theorem}\label{thm:Rinf-lamplighter}
Suppose that $\Gamma$ is odd-complete and $\Gamma_{\odd}$ is connected. Then $VA[\Gamma]/[T[\Gamma],T[\Gamma]]\cong\mathbb{Z}_2\wr\mathbb{Z}$, the subgroup $[T[\Gamma],T[\Gamma]]$ is characteristic, and $VA[\Gamma]$ has the $R_\infty$-property. In particular, $VA[I_2(m)]$ for $m\geq3$ odd, $VA[\tilde\A_2]$, and $VA[\Gamma]$ for each triangle $\Gamma$ with odd labels, have the $R_\infty$-property.
\end{theorem}

\begin{proof}
Let $T=T[\Gamma]$. Since $\Gamma_{\odd}$ is connected, Proposition~\ref{prop:Rinf-VAmodT} gives $VA[\Gamma]/T\cong\mathbb{Z}$, which is torsion-free. Hence, $T$ and $[T,T]$ are characteristic.

Define $\lambda:VA[\Gamma]\to L$ by setting $\lambda(\sigma_s)=a$ and $\lambda(\tau_s)=e$ for all $s\in S$. Since $\Gamma$ is odd-complete, each relation of Definition~\ref{def_virtual_artin_group} involves a pair $s\neq t$ with $m_{s,t}$ odd. The relations (1) map to $a^{m_{s,t}}=a^{m_{s,t}}$, and the relations (2) map to $e^2=1$ and $e^{m_{s,t}}=e^{m_{s,t}}$. In (3), we have $u=t$. Since $m_{s,t}-1$ is even, the word $\Prod_R(\tau_s,\tau_t,m_{s,t}-1)$ maps to $e^{m_{s,t}-1}=1$, and hence the relation maps to $a=a$. Thus, $\lambda$ is a well-defined surjective homomorphism. Since $\lambda(T)$ is the normal closure of $e$, which is the abelian group $B$, we obtain $\lambda([T,T])=1$. Hence, $\lambda$ induces a surjection $\bar\lambda:G\to L$, where $G=VA[\Gamma]/[T,T]$.

We claim that $\bar\lambda$ is injective. We denote images in $G$ by bars. The group $\bar T=T/[T,T]$ is abelian and is generated by conjugates of the involutions $\bar\tau_s$. Thus, it is an elementary abelian $2$-group, which we write additively. Let $s\neq t$ with $m=m_{s,t}$ odd. In the relation $\Prod_R(\tau_t,\tau_s,m)=\Prod_R(\tau_s,\tau_t,m)$, the left hand side contains $\tau_s$ exactly $\frac{m+1}{2}$ times and $\tau_t$ exactly $\frac{m-1}{2}$ times, and the right hand side the other way round. Hence, in $\bar T$, this relation reads $\bar\tau_s+\frac{m-1}{2}(\bar\tau_s+\bar\tau_t)=\bar\tau_t+\frac{m-1}{2}(\bar\tau_s+\bar\tau_t)$, that is, $\bar\tau_s=\bar\tau_t$. Further, since $\Prod_R(\tau_s,\tau_t,m-1)$ contains each of $\tau_s,\tau_t$ exactly $\frac{m-1}{2}$ times, its image in $\bar T$ is $\frac{m-1}{2}(\bar\tau_s+\bar\tau_t)=0$, and the relation (3) gives $\bar\sigma_s=\bar\sigma_t$. Since $\Gamma_{\odd}$ is connected, all the $\bar\sigma_s$ are equal to a single element $\bar\sigma$, and all the $\bar\tau_s$ are equal to a single element $\bar\tau$. Thus, $G$ is generated by $\bar\sigma$ and $\bar\tau$, where $\bar\tau^2=1$ and all conjugates of $\bar\tau$ lie in the abelian group $\bar T$. This gives $[\bar\tau,\bar\sigma^k\bar\tau\bar\sigma^{-k}]=1$ for all $k$. In view of the presentation of $L$, there is a surjective homomorphism $L\to G$ with $a\mapsto\bar\sigma$ and $e\mapsto\bar\tau$. Since the composite $L\to G\to L$ is the identity on generators, $\bar\lambda$ is an isomorphism, which proves the claim. The $R_\infty$-property now follows from Lemmas~\ref{lem:Rinf-lamplighter} and \ref{lemma:R1}.

Finally, note that $I_2(m)$ with $m$ odd, $\tilde\A_2$ and triangles with odd labels are odd-complete with connected odd graph. This completes the proof.
\end{proof}

\subsection{The mirror involution, graph automorphisms and the spherical types \texorpdfstring{$\D_n$}{Dn} and \texorpdfstring{$\E_k$}{Ek}}\label{subsec:Rinf-outer}

Recall the involution $\zeta_\Gamma$ of $VA[\Gamma]$ ($\sigma_s\mapsto\sigma_s^{-1}$, $\tau_s\mapsto\tau_s$) and, for $\kappa\in\Aut(\Gamma)$, the automorphism $\tilde\kappa$ ($\sigma_s\mapsto\sigma_{\kappa(s)}$, $\tau_s\mapsto\tau_{\kappa(s)}$). Note that both are defined for each Coxeter graph $\Gamma$ (Lemma~\ref{lem:graphaut}(1)).

\begin{proposition}\label{prop:Rinf-graphaut}
Let $\Gamma$ be a finite Coxeter graph with at least one vertex, let $\kappa\in\Aut(\Gamma)$, $a\in\{0,1\}$ and $g\in VA[\Gamma]$. Then $R(c_g\circ\zeta_\Gamma^a\circ\tilde\kappa)=\infty$.
\end{proposition}

\begin{proof}
Let $\phi=c_g\circ\zeta_\Gamma^a\circ\tilde\kappa$. By Lemma~\ref{lem:autinn}, we have $R(\phi)=R(\zeta_\Gamma^a\tilde\kappa)$, and hence we can assume that $g=1$.
\par
\emph{Case 1: $\Gamma$ is not spherical.} We have $\pi_K\circ\zeta_\Gamma=\pi_K$ and $\pi_K\circ\tilde\kappa=\kappa\circ\pi_K$, where $\kappa$ also denotes the induced automorphism of $W[\Gamma]$. By Lemma~\ref{lemma:R1}, we have $R(\phi)\ge R(\kappa)$. Since the automorphism $\kappa$ of the infinite Coxeter group $W[\Gamma]$ permutes the standard generators, we obtain $R(\kappa)=\infty$ by a result of Soroko \cite[Theorem 1]{Soroko-LP}.
\par

\emph{Case 2: $\Gamma$ is spherical.} Let $N$ be the normal closure of $\{\sigma_s^2\mid s\in S\}$ in $VA[\Gamma]$. Since $\zeta_\Gamma(\sigma_s^2)=\sigma_s^{-2}$ and $\tilde\kappa(\sigma_s^2)=\sigma_{\kappa(s)}^2$, the subgroup $N$ is $\phi$-invariant. As in the proof of Proposition~\ref{prop:Rinv} (with $X=\Phi=\Phi[\Gamma]$), we have $Q=VA[\Gamma]/N\cong W_\Phi\rtimes W$, where $W=W[\Gamma]$ and $W_\Phi$ is the Coxeter group on $\{\delta_\beta\mid\beta\in\Phi\}$ with Coxeter matrix $\widehat M$. The automorphism $\bar\phi$ of $Q$ induced by $\phi$ is $\bar\kappa$: $\delta_\beta\mapsto\delta_{\kappa(\beta)}$, $\iota(w)\mapsto\iota(\kappa w\kappa^{-1})$, since $\zeta_\Gamma$ induces the identity on $Q$. By Lemma~\ref{lemma:R1}, it suffices to prove that $R(\bar\kappa)=\infty$.
\par
Note that $W_\Phi$ is a $\bar\kappa$-invariant subgroup of index $|W|<\infty$ in $Q$, and $\bar\kappa|_{W_\Phi}$ permutes the Coxeter generators $\delta_\beta$ $(\beta\in\Phi)$ of $W_\Phi$. Further, $W_\Phi$ is finitely generated, since $\Phi$ is finite, and it is infinite, since it contains the infinite dihedral group $\langle\delta_\beta,\delta_{-\beta}\rangle$ for each $\beta\in\Phi$ (Lemma~\ref{rmk:infty}). Hence, $R(\bar\kappa|_{W_\Phi})=\infty$ by \cite[Theorem 1]{Soroko-LP}, and $R(\bar\kappa)=\infty$ by Lemma~\ref{lemma:R2}. This completes the proof.
\end{proof}

\begin{theorem}\label{thm:Rinf-outer}
Let $\Gamma$ be one of $\D_n$ $(n\geq5)$, $\E_6$, $\E_7$, $\E_8$, or $\A_n$ $(n\geq4)$. Then $VA[\Gamma]$ has the $R_\infty$-property.
\end{theorem}

\begin{proof}
For $\D_n$ and $\E_k$, it follows from Theorem~\ref{thm:outer-spherical} that each automorphism of $VA[\Gamma]$ is of the form $c_g\circ\zeta_\Gamma^a\circ\tilde\kappa$ with $g\in VA[\Gamma]$, $a\in\{0,1\}$ and $\kappa\in\Aut(\Gamma)$. For $\A_n$ with $n\geq4$, we have $VA[\A_n]=VB_{n+1}$, and Bellingeri and Paris \cite[Corollary 2.5]{MR4117062} proved that $\Out(VB_{n+1})$ is generated by the classes of $\zeta_{\A_n}$ and $\zeta_1$, where $\zeta_1=c_{\iota(w_0)}\circ\tilde\kappa_0$ by Lemma~\ref{lem:graphaut}(2). In all these cases, the result follows from Proposition~\ref{prop:Rinf-graphaut}.
\end{proof}

For $\A_n$, Theorem~\ref{thm:Rinf-outer} recovers a part of the theorem of Dekimpe, Gon\c{c}alves, and Ocampo \cite[Theorems 2 and 3]{MR4797462}, who proved by a different method that $VB_n$ has the $R_\infty$-property for each $n\geq2$. We also note that Proposition~\ref{prop:Rinf-graphaut} gives a second proof of Theorem~\ref{thm:Rinfty} for $VA[\B_n]$. Further, Proposition~\ref{prop:Rinf-graphaut} shows that, for each finite Coxeter graph $\Gamma$, if $\Out(VA[\Gamma])$ is generated by the classes of $\zeta_\Gamma$ and of the $\tilde\kappa$ with $\kappa\in\Aut(\Gamma)$, then $VA[\Gamma]$ has the $R_\infty$-property. Thus, the remaining cases reduce to the determination of outer automorphism groups.

We conclude with Table~\ref{tab:Rinf}, which summarises the status of the irreducible spherical, affine and right-angled types. In view of Proposition~\ref{prop:Rinf-products}, a reducible graph has the $R_\infty$-property as soon as one of its components has it.

\begin{table}[ht]
\centering
\renewcommand{\arraystretch}{1.15}
\begin{tabular}{p{5.2cm}p{3.5cm}p{6.5cm}}
\hline
Type of $\Gamma$ & $R_\infty ~\textrm{for}~VA[\Gamma]$ & Reason \\
\hline
$\A_1$ & Yes & Proposition~\ref{prop:Rinf-freeproduct} \\
$\A_n$ for $n\geq2$ & Yes & \cite{MR4797462}; also Theorem~\ref{thm:Rinf-lamplighter}  for $n=2$ and Theorem~\ref{thm:Rinf-outer} for $n\geq4$  \\
$\B_2=I_2(4)$, $\mathcal{G}_2=I_2(6)$, $I_2(2k)$ & Yes & Theorem~\ref{thm:Rinf-oddcontraction} and \cite{MR4504121} \\
$I_2(m)$  for  $m\geq5$ odd & Yes & Theorem~\ref{thm:Rinf-lamplighter} \\
$\B_n$  for $n\geq5$ & Yes & Theorem~\ref{thm:Rinfty} \\
$\D_n$ for $n\geq5$; $\E_6,\E_7,\E_8$ & Yes & Theorem~\ref{thm:Rinf-outer} \\
$\B_3,\B_4,\D_4,\mathcal{F}_4,\mathcal{H}_3,\mathcal{H}_4$ & Open & Reduces to $\Out$ (Proposition~\ref{prop:Rinf-graphaut}) \\
\hline
$\tilde\A_1=I_2(\infty)$ & Yes & Proposition~\ref{prop:Rinf-freeproduct} \\
$\tilde\A_2$ & Yes & Theorem~\ref{thm:Rinf-lamplighter} \\
$\tilde{\mathcal C}_2=\tilde\B_2$ & Yes & Theorem~\ref{thm:Rinf-oddcontraction} and \cite{MR4504121} \\
Other affine types & Open & Reduces to $\Out$ (Proposition~\ref{prop:Rinf-graphaut}) \\
\hline
Right-angled & Yes & \cite[Theorem~4.2]{DKNS}; Corollary~\ref{cor:Rinf-spherical}(2) \\
\hline
\smallskip
\end{tabular}
\caption{The $R_\infty$-property for $VA[\Gamma]$.}\label{tab:Rinf}
\end{table}

\section*{Declarations}

\noindent\textbf{Acknowledgements.} PK thanks BIMSA for the institute postdoctoral fellowship. MS acknowledges support from the ARG MATRICS grant (No. ANRF/ARGM/2025/000406/MTR). 
\medskip

\noindent\textbf{AI Declaration.}  
In the preparation of this manuscript, the authors used LLM-based tools for language refinement and assistance in identifying potential inconsistencies in the exposition. All mathematical results and proofs were developed by the authors and independently verified. The authors have carefully reviewed the manuscript and assume full responsibility for its content.
\medskip

\noindent\textbf{Competing Interests.} There are no competing interests.

\end{document}